\documentclass[11pt]{amsart}
\usepackage[utf8]{inputenc}
\usepackage{amsmath,amssymb,graphicx}
\usepackage{float}
\usepackage[hidelinks]{hyperref}
\usepackage[a4paper,hmargin=3cm,vmargin=3cm]{geometry}
\usepackage{orcidlink}
\usepackage{tikz}     
\usepackage{amssymb} 
\usepackage{adjustbox} 
\usetikzlibrary{arrows.meta,shapes.geometric} 

\newtheorem{theorem}{Theorem}[section]
\newtheorem{lemma}[theorem]{Lemma}
\theoremstyle{remark}
\newtheorem{remark}[theorem]{Remark}

\numberwithin{equation}{section}
\makeatletter
\renewcommand{\@biblabel}[1]{#1.}
\makeatother
\newcommand{\bt}{\mathbf{t}}
\newcommand{\be}{\mathbf{e}}
\newcommand{\bJ}{\mathbf{J}}
\newcommand{\RR}{\mathbb{R}}
\newcommand{\ZZ}{\mathbb{Z}}
\newcommand{\NN}{\mathbb{N}}
\begin{document}
\title[]{On Mixed-Type Higher-Order Three-Term Recurrences}
\author{Ulises Fidalgo\,\orcidlink{0000-0002-2084-1099}}
\address{Division of Science and Mathematics, Lorain County Community College, 1005 N Abbe Rd, Elyria, OH 44035, USA.}
\email{ufidalgo@lorainccc.edu}
\author{Edmundo J. Huertas\,\orcidlink{0000-0001-6802-3303}}
\address{Centro de Estudios Matem\'aticos, Facultad de Ciencias de la Empresa y la Tecnolog\'ia, Universidad a Distancia de Madrid (UDIMA). Ctra. de La Coru\~na, km 38.500, v\'ia serv. No.~15 C.P.: 28400 - Collado Villalba, Madrid, Spain.}
\email{edmundojose.huertas@udima.edu}
\subjclass[2020]{Primary 42C05, 15B05; Secondary 30C15, 15A18}
\date{\today}
\keywords{Mixed-type multiple orthogonal polynomials, higher-order three-term recurrence relations, zero distribution, starlike sets, interlacing of zeros, banded Toeplitz matrices, persymmetric matrices, matrix pencils, generalized eigenvalues}
\begin{abstract}
We consider a sequence of mixed-type multiple orthogonal polynomials generated by a higher-order three-term recurrence relation with constant positive coefficients. We prove that the nontrivial components of the corresponding polynomial vectors have all their zeros on starlike sets and that their zeros exhibit specific interlacing properties. For coprime lags we characterize the shifts of the index for which the zeros off the origin interlace strictly on each arm.
\end{abstract}
\maketitle
\section{Introduction}
Since the early 2000s, considerable attention has been devoted to type II polynomial sequences satisfying higher-order three-term recurrence relations and their connections with multiple orthogonality; see, for instance, \cite{AKS,AKV,BB,DL,AL1,AL2,AE}. In \cite{Fpub}, we established a connection between a bulk-service queueing model, in which customers are served in groups of fixed size, and sequences of type I and type II polynomials generated by higher-order three-term recurrence relations with constant coefficients. In that work, we did not need to investigate the algebraic properties of the type I polynomials, since type II and type I polynomials were dual, and they satisfy a biorthogonality relation. We could therefore rely on the existing results concerning type II polynomials developed in the aforementioned references.

Our motivation for this work comes from extending the results of \cite{Fpub} to a more general queueing model in which customers both arrive and are served in two corresponding groups of fixed size. This extension leads naturally to mixed-type polynomial sequences generated by higher-order three-term recurrence relations with constant coefficients. Unlike the previous setting, the analysis now requires a detailed understanding of the algebraic properties of these mixed-type polynomials. In the present paper, we investigate the zero distribution of the components of such polynomial sequences. Mixed-type polynomials provide a natural generalization of type I and type II polynomials, which arise as particular cases of this broader framework.

A precedent for our work can be found in \cite{BBpub}, where the authors established certain algebraic properties of the zeros of polynomial sequences satisfying a system of orthogonality conditions known as $d$-orthogonality, which, in our terminology, corresponds to a particular case of type II multiple orthogonality. Such sequences satisfy a higher-order recurrence relation involving $d+2$ consecutive polynomials. In the present work, we investigate the properties of sequences of vector polynomials associated with a mixed-type orthogonality structure and generated by the following recurrence relation.

Let $m,N\in\mathbb{N}$ satisfy $N>m$. Set
\[
\mathbb{F}=\mathbb{Z}_+\cup\{-N+m,\ldots,-1\}.
\]
We consider the sequence of vector polynomials
\[
\bt=\{\bt_n=(t_{0,n},\ldots,t_{m-1,n})\}_{n\in\mathbb{F}},
\]
defined by the higher-order three-term recurrence relation
\begin{equation}\label{recurrence}
\begin{array}{l}
z\,\bt_{n-m}(z)=\bt_n(z)+a\,\bt_{n-N}(z),\quad n\ge m,\quad a>0,\\[12pt]
\text{with initial conditions:}\\[12pt]
\bt_{-N+m}=\bt_{-N+m+1}=\cdots=\bt_{-1}=(0,\ldots,0),\\[12pt]
\bt_0=(1,0,\ldots,0),\ldots,\bt_{m-1}=(0,\ldots,0,1).
\end{array}
\end{equation}
The initial conditions establish a diagonal pattern among the components of the vector polynomials, which is propagated throughout the sequence by the recurrence relation. Consequently, all component sequences have the same structure, and it suffices to study the first component, which we denote by
\[
t_n:=t_{0,n}=t_{1,n+1}=\cdots=t_{m-1,n+m-1},\qquad n\in\mathbb{F}.
\]
The polynomials $\{t_n\}$ satisfy the scalar recurrence relation
\begin{equation}\label{recurrencecomponent0}
\begin{aligned}
t_n(z)&=zt_{n-m}(z)-a\,t_{n-N}(z), &&n\in\mathbb{N},\\
t_n&=0, &&n=-N+1,\ldots,-1,\\
t_0&=1.
\end{aligned}
\end{equation}

Before stating our main results, we briefly discuss the case in which
$m$ and $N$ are not relatively prime. Let $\gcd(m,N)=\alpha>1$ and write
\[
m=\alpha r,\qquad N=\alpha M,\qquad \gcd(r,M)=1.
\]
We observe that $t_n\equiv0$ for every positive integer
$n=\alpha h+s$, with $h\in\ZZ$ and $s\in\{1,\ldots,\alpha-1\}$.

Indeed, this follows by induction on $n$. Suppose that $\alpha$ does not divide $n$. Since $\alpha$ divides both $m$ and $N$, the indices
$n-m$ and $n-N$ are congruent to $n$ modulo $\alpha$, and hence neither of them can be zero. If either index is negative, the corresponding polynomial vanishes by the initial conditions. Otherwise, it is a positive integer strictly less than $n$, and the same conclusion  follows from the induction hypothesis. The initial step $n=1$ is covered by the initial conditions. Consequently, \eqref{recurrencecomponent0} yields $t_n\equiv0$.

In view of the preceding observation, we shall henceforth assume that $\gcd(m,N)=1$. Under this assumption, as shown in Appendix~\ref{appendix}, every $n\in\mathbb{Z}_+$ admits a unique decomposition of the form

\[
n=m\bigl(N\tau(n)+k(n)\bigr)+N\ell(n),
\]
where
\[
k(n)\in\{0,\ldots,N-1\},\qquad
\ell(n)\in\{0,\ldots,m-1\},\qquad
\tau(n)\in\mathbb{Z}.
\]

\begin{theorem}\label{mainstarstructure}  Set $\gcd(m,N)=1$. For each $n \in \ZZ_{+}$ there exists a unique polynomial $p_n$ such that
\begin{equation}\label{starsymmetry}
t_n(z)=(-1)^{\ell(n)}z^{k(n)}p_n(z^N).
\end{equation}

Moreover, whenever it is nonzero, $p_n$ has a positive leading coefficient and
\[
\deg p_n=\tau(n)\quad\text{if }\tau(n)\geq0,
\qquad
\tau(n)<0\implies p_n\equiv0.
\]

The polynomials $\{p_n\}$ satisfy the following recurrence for $n\geq1$, with initial conditions $p_0=1$ and $p_j=0$ for $j<0$

\[p_n(x)=\begin{cases}
x\,p_{n-m}(x)+(-1)^{m}a\,p_{n-N}(x),&k(n)=0\text{ and }\ell(n)=0,\\[6pt]
x\,p_{n-m}(x)+a\,p_{n-N}(x),&k(n)=0\text{ and }\ell(n)\ne0,\\[6pt]
p_{n-m}(x)+(-1)^{m}a\,p_{n-N}(x),&k(n)\ne0\text{ and }\ell(n)=0,\\[6pt]
p_{n-m}(x)+a\,p_{n-N}(x),&k(n)\ne0\text{ and }\ell(n)\ne0.
\end{cases}\]
\end{theorem}

\begin{theorem}\label{main} Set $\gcd(m,N)=1$. Then all the zeros of every nonzero polynomial $t_n$ lie in a starlike set with vertex at the origin, whose $N$ radial arms pass through the $N$ distinct solutions of
\[
z^N+(-1)^m=0.
\]
Moreover, the zero at the origin may have multiplicity greater than one, whereas all other zeros are simple and equally distributed among the $N$ radial arms.
\end{theorem}

\section{Proof of Theorem \ref{mainstarstructure}}\label{previous}

We shall prove by induction on $n\ge0$ that
\[t_n(z)=(-1)^{\ell(n)}z^{k(n)}p_n(z^N)\]
for some polynomial $p_n$ with $\deg p_n=\tau(n)$ and a positive leading coefficient.

\noindent\textbf{Base case: $n=0$.} Then $k(0)=\ell(0)=\tau(0)=0$, $t_0=1$, so $p_0\equiv1$.

\noindent\textbf{Small case $n$: $1\le n\le m<N$.} Repeated use of recurrence reaches only negative indices in $\{-N+1,\ldots,-1\}$, so $t_{n-N}\equiv0$ and
\[
t_{n-m}=\left\{\begin{array}{ccc}
  1   & \mbox{if} & n=m, \\
  0    & \mbox{if} & n<m.
\end{array}
\right.
\]

\noindent\textbf{Small case $n$: $m< n <N$.} We also have $t_{n-N}\equiv 0$ and
\[
t_{n-m}=\begin{cases}
z^{(n-m)/m}, & \text{if } m\mid n,\\
0, & \text{otherwise}.
\end{cases}
\]
Consequently,
\[
t_n=
\begin{cases}
z^{n/m}, & \text{if } m\mid n,\\
0, & \text{otherwise}.
\end{cases}
\]

\noindent\textbf{Inductive step:} Assume the representation holds for all indices $<n$. Then, using the recurrence and the induction hypothesis,
\begin{equation}\label{recurrencep}
\begin{split}
t_n(z)=z\,t_{n-m}(z)-a\, t_{n-N}(z)=(-1)^{\ell(n-m)}z^{k(n-m)+1}p_{n-m}(z^N)\\
-a(-1)^{\ell(n-N)}z^{k(n-N)}p_{n-N}(z^N).
\end{split}\end{equation}
From the congruence defining $k(n)$ we have
\[k(n-m)\equiv k(n)-1\pmod N,\qquad k(n-N)=k(n),\]
and from the arithmetic decomposition,
\[
z^{k(n-m)+1}=\begin{cases}z^{k(n)},&k(n)\ne0,\\z^N,&k(n)=0,\end{cases}
\]
with
\[
\ell(n-m)=\ell(n),\quad
\ell(n-N)=\begin{cases}\ell(n)-1,&\ell(n)\ne0,\\m-1,&\ell(n)=0,\end{cases}
\]
and
\[
\tau(n-m)=\begin{cases}\tau(n)-1,&k(n)=0,\\\tau(n),&k(n)\ne0,\end{cases}\quad
\tau(n-N)=\begin{cases}\tau(n)-1,&\ell(n)=0,\\\tau(n),&\ell(n)\ne0.\end{cases}
\]
\noindent\textbf{Case analysis:}
\begin{enumerate}
\item \textbf{Case 1: $k(n)=0$, $\ell(n)=0$} Then $z^{k(n-m)+1}=z^N$ and $(-1)^{\ell(n-N)}=(-1)^{m-1}$, and taking into account (\ref{recurrencep}), we obtain that
\[t_n(z)=(-1)^0z^0p_n(z^N)=(-1)^0z^Np_{n-m}(z^N)-a(-1)^{m-1}p_{n-N}(z^N).\]
The recurrence becomes
\[p_n(x)=x\,p_{n-m}(x)+a\,(-1)^{m}p_{n-N}(x),\qquad x=z^N.\]
Degree analysis: since $k(n)=0$ $\deg(x\,p_{n-m})=\tau(n-m)+1=\tau(n)$ and taking into account $\ell(n)=0$ we have that $\deg p_{n-N}=\tau(n)-1$, then $\deg(x\,p_{n-m})=\tau(n)$ dominates the degree of $p_{n-N}$, so $\deg p_n=\tau(n)$, with positive leading coefficient.
\item \textbf{Case 2: $k(n)=0$, $\ell(n)\ne0$} Now $z^{k(n-m)+1}=z^N$, $\ell(n-N)=\ell(n)-1$, and the recurrence simplifies to
\[t_n(z)=(-1)^{\ell(n)}p_n(z^N)=(-1)^{\ell(n)}z^Np_{n-m}(z^N)+a(-1)^{\ell(n)}z^0p_{n-N}(z^N),\]
hence
\[p_n(x)=x\,p_{n-m}(x)+a\,p_{n-N}(x).\]
Degree analysis: as in the previous situation where also $k(n)=0$, we have that $\deg(x\,p_{n-m})=\tau(n-m)+1=\tau(n)$ which coincides with $\deg p_{n-N}=\tau(n)$. Since $a>0$ and the leading coefficients of the polynomials $p_{n-m}$ and $p_{n-N}$ are positive then $\deg p_n=\tau(n)$, with also a positive leading coefficient.
\item \textbf{Case 3: $k(n)\ne0$, $\ell(n)=0$} Here $z^{k(n-m)+1}=z^{k(n)}$ and $(-1)^{\ell(n-N)}=(-1)^{m-1}$. The recurrence is
\[p_n(x)=p_{n-m}(x)+(-1)^{m}a\,p_{n-N}(x).\]
Degree analysis: observe that $\deg p_{n-m}=\tau(n)$ and $\deg p_{n-N}=\tau(n)-1$, then $\deg p_n=\tau(n)$ with a positive leading coefficient.
\item \textbf{Case 4: $k(n)\ne0$, $\ell(n)\ne0$} We have $z^{k(n-m)+1}=z^{k(n)}$ and $\ell(n-N)=\ell(n)-1$, giving
\[p_n(x)=p_{n-m}(x)+a\,p_{n-N}(x).\]
Degree analysis: $\deg p_n=\deg p_{n-m}=\deg p_{n-N}=\tau(n)$, leading coefficient positive.
\end{enumerate}
Uniqueness of $p_n$ follows from the uniqueness of the decomposition
\[t_n(z)=(-1)^{\ell(n)}z^{k(n)}p_n(z^N),\quad 0\le k(n)\le N-1,\ 0\le\ell(n)\le m-1.\]
Hence, the factorization holds for all $n\ge0$, the polynomials $p_n$ satisfy the stated recurrence, have positive leading coefficients, and $\deg p_n=\tau(n)$, with $p_n\equiv0$ if $\tau(n)<0$.

\section{Proof of Theorem \ref{main}}\label{Starlike}

Taking into account the symmetry relation \eqref{starsymmetry} in Theorem~\ref{mainstarstructure}, we conclude that if $p_n\not\equiv0$, and $p_n$ has a zero in the following subset of the real line,
\[
\mathbb{R}_{<^{m}}=\{x\in\mathbb{R}\mid (-1)^m x<0\},
\]
then $t_n$ has at least $N$ zeros in the starlike set, equally distributed among its $N$ radial arms. Consequently, for $\tau(n) >0$, the proof of Theorem \ref{main} reduces to showing that $t_n$ has exactly $\tau(n)$ simple zeros in $\mathbb{R}_{<^{m}}$. We therefore establish the following lemma:

\begin{lemma}\label{realprojection}
For every $n\in\mathbb{Z}_+$ such that $\tau(n)>0$, the polynomial $t_n$ has exactly $\tau(n)$ simple zeros in $\mathbb{R}_{<^{m}}$.
\end{lemma}

\begin{proof} We prove Lemma \ref{realprojection} by induction.

\noindent\textbf{Base case:} First we find the maximum value of $n=m\bigl(N\tau(n)+k(n)\bigr)+N\ell(n)$ subject to $\tau(n)<0$. This means that $\tau(n)=-1$, $k(n)=N-1$ and $\ell(n)=m-1$, hence
\[n=m(-N+N-1)+N(m-1)=mN-m-N.\]

Let us observe that the first two values of $n=m\bigl(N\tau(n)+k(n)\bigr)+N\ell(n)$, where $\tau=1$ such that $k(n)=0$, are $n=m N$ and $n=(m+1)N$. Notice that the $p_n$, $n\in\{-N+1,\cdots,(m+1)N-1\}\setminus\{m N\}$, are all constant functions, and the statement holds trivially. In the first case $k(n)=\ell(n)=0$ and $\tau(n-m)=\tau(n-N)=0$. Taking into account the recurrence relation in (\ref{recurrencep}) we have that
\[
p_n(x)=x\,p_{n-m}+(-1)^{m}a\,p_{n-N},\]
where $p_{n-m}$, $p_{n-N}$, and $a$ are positive constant functions, hence the linear function $p_n$ vanishes at the point
\[(-1)^{m-1}\frac{a\,p_{n-N}}{p_{n-m}}\in\RR_{<^{m}}.\]
In the second case $k(n)=0$ and $\ell(n)=1$. We have that $\tau(n-m)=0$ and $\tau(n-N)=1$. Let us observe that $n-N=m N$ and we know that
\[p_{m N}(x)=\alpha x-(-1)^{m-1}\beta,\qquad\alpha>0\text{ and }\beta>0.\]
Using the recurrence relation in (\ref{recurrencep}) we arrive at:
\[p_n(x)=x\,p_{n-m}+a\,\alpha x-(-1)^{m-1}a\,\beta=(p_{n-m}+a\alpha)x-(-1)^{m-1}a\,\beta.\]
Since $\alpha$, $\beta$, $p_{n-m}$, and $a$ are all positive, the polynomial $p_n$ vanishes at
\[(-1)^{m-1}\frac{a\beta}{p_{n-m}+a\alpha}\in\RR_{<^{m}}.\]
We observe that
\[mN-m-N+2m<(m+1)N.\]

\medskip

\noindent\textbf{Inductive step:} Assuming the statement is satisfied for an $n-2m\ge(m+1)N$ and we shall prove it for $n$. Recall that $p_n(x)$ has $\tau(n)$ simple zeros on $\RR_{<^{m}}$ if and only if $t_n$ also has $\tau(n)$ roots in $\RR_{<^{m}}$. The recurrence relation in (\ref{recurrencecomponent0}) has the following matrix formulation
\begin{equation}
\bJ_{n}(z)\mathbf{v_{n}}(z)=-t_{n}(z)\,\be_n\end{equation}
where
\[\mathbf{v_{n}}^{\top}(z)=(t_0(z),t_1(z),\ldots,t_{n-1}(z)),\quad\be_{n}^{\top}=(0,0,\ldots,0,1)\in\RR^n,\]
and the $n\times n$ matrix function $\bJ_{n}(z)=[d_{i,j}]_{(i,j)\in\{1,\ldots,n\}^2}$ has entries defined by
\[d_{i,j}(z)=\begin{cases} 1,&\text{if }j=i+1,\\[6pt]-z,&\text{if }i=j+m-1,\\[6pt]a&\text{if }i=j+N-1,\\[6pt]0,&\text{otherwise.}\end{cases}\]
schematically (in the particular case of $m=3$ and $N=5$, and $n=7$)
\[\bJ_7(z)=\begin{pmatrix}
0&1&0&0&0&0&0\\0&0&1&0&0&0&0\\-z&0&0&1&0&0&0\\0&-z&0&0&1&0&0\\a&0&-z&0&0&1&0\\0&a&0&-z&0&0&1\\0&0&a&0&-z&0&0
\end{pmatrix}.\]

For a given $n \geq 1$, with $t_n\not\equiv0$ the zeros of $t_n$ can be characterized as the finite generalized eigenvalues associated with the matrix \(\bJ_n(z)\). More precisely, \(t_n\) and \(\det\bJ_n(z)\) have the same zeros. In fact, replacing the first column by $\bJ_n\mathbf v_n$ leaves the determinant unchanged, since $t_0=1$. Expanding along this column and using the unit triangular minor, we get
\begin{equation}\label{eq:pencil}
 \det\bJ_n(z)=(-1)^n t_n(z).
\end{equation}
This identity also holds when the pencil is singular for all $z$.

In \cite{MauKui}, the authors investigate the asymptotic behavior of the generalized eigenvalues associated with a class of matrices they call banded Toeplitz matrices, which includes our matrices as a special case. Owing to the simpler structure of our matrices, we are able to determine algebraically the starlike set in which these generalized eigenvalues lie.

For the following reduction assume $n-2m\ge(m+1)N$. Since each of the first \(m-1\) rows and the last \(m-1\) columns contains exactly one nonzero entry, successive cofactor expansions along these rows and columns reduce the determinant to
\[
\det\begin{pmatrix}
-z&\be_1^\top&0\\[9pt]
a\be_{N-m}&\bJ_{n-2m}(z)&\be_{n-2m}\\[9pt]
0&a\be_{n-m-N}^\top&-z
\end{pmatrix},
\]
which therefore has the same zeros as \(\det\bJ_n(z)\). Here, \(\be_j\in\mathbb{R}^{n-2m}\) denotes the \(j\)-th column of the identity matrix of order \(n-2m\). The matrix \(\bJ_{n-2m}(z)\) has the same structure as \(\bJ_n(z)\), but with \(2m\) fewer rows and columns.

Since $n-2m\ge(m+1)N$, we write
\[\det\bJ_n=C\det\begin{pmatrix}
-z&\be_1^\top&0\\[9pt]
a\be_{N-m}&\bJ_{n-2m}(z)&\be_{n-2m}\\[9pt]
0&a\be_{n-m-N+1}^\top&-z
\end{pmatrix},\]
where $C$ is an arbitrary constant whose value does not matter, so we take $C=1$, since the two groups of $m-1$ cofactor expansions have the same sign $(-1)^{m-1}$. Actually, after some permutation we obtain the following with the same constant $C$
\[\det\bJ_n=C\det\begin{pmatrix}\bJ_{n-2m}(z)&a\be_{N-m}&\be_{n-2m}\\[9pt]\be_1^\top&-z&0\\[9pt]a\be_{n-m-N+1}^\top&0&-z\end{pmatrix}.\]
Since $n-2m\ge(m+1)N$, the polynomial $p_{n-2m}$ is not the zero constant function, and $\bJ_{n-2m}(z)$ is singular only at a finite number of points. This means that its inverse is well defined almost everywhere.

Using the block determinant formula we obtain that
\[\det\bJ_n(z)=\]
\[C\det\bJ_{n-2m}(z) \times \det\left[z\mathbb{I}-\begin{pmatrix}\be_1^\top\\[9pt]a\be_{n-m-N+1}^\top\end{pmatrix}\bJ_{n-2m}^{-1}(z)\begin{pmatrix}a\be_{N-m}&\be_{n-2m}\end{pmatrix}\right]\]
Note that the second determinant is a rational function whose poles are exactly at the singular points of $\bJ_{n-2m}(z)$. We shall prove that this rational function interlaces its real zeros with the ones of $\bJ_{n-2m}$. We only need to study what happens in the real line, because using the symmetry exposed in Theorem \ref{mainstarstructure}, the behavior in the other star arms must be the same.

The second determinant can have poles only at zeros of $t_{n-2m}$. The factorization in Theorem~\ref{mainstarstructure} permits a direct comparison on each arm.

Observe that $\bJ_{n-2m}$ is persymmetric. This means that
\[\bJ_{n-2m}\mathbf{P}=\mathbf{P}\bJ_{n-2m}^{\top}\]
where
\[\mathbf{P}=\begin{pmatrix}0&0&\cdots&0&1\\[9pt]0&0&&1&0\\[9pt]\vdots&&&&\vdots\\[9pt]0&1&&0&0\\[9pt]1&0&\cdots&0&0\end{pmatrix}.\]

Here $\mathbf P$ denotes the reversal matrix, i.e., $\mathbf P_{ij}=1$ if $i+j=n-2m+1$ and $\mathbf P_{ij}=0$ otherwise. Consider $x_j\in\RR_{<^{m}}$ one of the $\tau(n-2m)$ real roots different from the origin of the polynomial $t_{n-2m}$. Since $\bJ_{n-2m}(z)$ is persymmetric and this root $x_j$ is simple we can find a column vector $\mathbf{b}\in\RR^{n-2m}$ such that
\[\bJ_{n-2m}(z)\sim(z-x_j)\mathbf{b}^{\top}\mathbf{b}\mathbf{P}\quad\text{as }z\to x_j,\]
We also have that
\[\bJ_{n-2m}^{-1}(z)\sim\frac{1}{z-x_j}\mathbf{b}^{\top}\mathbf{b}\mathbf{P}\quad\text{as }z\to x_j,\]
Let us consider the rational function
\[R(z)=\det\left[z\mathbb{I}-\begin{pmatrix}\be_1^\top\\[9pt]a\be_{n-N-m}^\top\end{pmatrix}\bJ_{n-2m}^{-1}(z)\begin{pmatrix}a\be_{N-m}&\be_{n-2m}\end{pmatrix}\right]\]
and study its behavior around $z\to x_j$ we observe that
\[\lim_{z\to x_j}(z-x_j)R(z)=(-1)^2\det\left[\begin{pmatrix}\be_1^\top\\[9pt]a\be_{n-N-m}^\top\end{pmatrix}\mathbf{b}^{\top}\mathbf{b}\mathbf{P}\begin{pmatrix}a\be_{N-m}&\be_{n-2m}\end{pmatrix}\right]>0.\]
This implies that the rational function $R$ changes sign in between two poles. Hence $\det\bJ_n$ has an odd number of zeros in between of $\det\bJ_{n-2m}$.

Recall $n=m(N\tau(n)+k(n))+N\ell(n)$, $k(n)\in\{0,1,\ldots,N-1\}$ and $\ell(n)\in\{0,1,\ldots,m-1\}$. We then have:
\[\tau(n-2m)=\begin{cases}\tau(n)&\text{if }k(n) \geq 2\\\tau(n)-1&\text{otherwise}\end{cases},\]
\[k(n-2m)=\begin{cases}k(n)-2&\text{if }k(n)\ge2,\\k(n)+N-2&\text{otherwise}\end{cases}\quad\text{and }\ell(n-2m)=\ell(n).\]
When $k(n)\ge2$, since $\deg p_n=\deg p_{n-2m}$, we have that
\[\frac{t_n(z)}{t_{n-2m}(z)}=z^2\frac{p_n(z^N)}{p_{n-2m}(z^N)}\to\infty\text{ as }z\to\pm\infty.\]
 When $N$ is even $t_n(z)$ is symmetric with respect to the imaginary axis. The interlacing implies that all the zeros of $p_n$ must be real. Set now $N$ odd. If all the zeros of $p_{n-2m}$ are negative, then $p_n$ must vanish before the first zero of $p_{n-2m}$, and then all roots of $p_n$ are negative. Analogously when the zeros of $p_{n-2m}$ are positive, then $p_n$ cannot have any negative root.

When $k(n)<2$ we arrive at a similar conclusion. There $\deg p_n=\deg p_{n-2m}+1$ and, on dividing the two factorizations we obtain
\[\frac{t_n(z)}{t_{n-2m}(z)}=z^{2-N}\frac{p_n(z^N)}{p_{n-2m}(z^N)}\to\infty\text{ as }z\to\pm\infty.\] Thus the power of $z$ at the origin depends on $k(n)$, although the quotient grows quadratically at infinity in both cases. This completes the proof.
\end{proof}

\section{Appendix \ref{main}}\label{appendix}

\begin{lemma}\label{Euclidgen}
Let $d_1,d_2\in\NN$ with $\gcd(d_1,d_2)=1$. Then every integer $n\in\ZZ$ admits a unique representation of the form
\[n=d_1\tau+d_2\ell,\qquad \tau\in\ZZ,\quad\ell\in\{0,1,\ldots,d_1-1\}.\]
\end{lemma}
\begin{proof}
Consider the set
\[\mathbb{E}=\{d_1\tau+d_2\ell:\tau\in\ZZ,\ \ell\in\{0,1,\ldots,d_1-1\}\}.\]

We shall show $\mathbb{E}=\ZZ$. Observe that $0\in \mathbb{E}$ (take $\tau=\ell=0$). Moreover, if $u=d_1\tau+d_2\ell\in \mathbb{E}$, then
\[-u=d_1(-\tau-d_2)+d_2(d_1-\ell),\]
and for $\ell>0$, since $d_1-\ell\in\{0,1,\ldots,d_1-1\}$, it follows that $-u\in \mathbb{E}$. If $\ell=0$ we simply take $-u=d_1(-\tau)+d_2\cdot0$. Furthermore, if $u_k=d_1\tau_k+d_2\ell_k\in \mathbb{E}$ for $k=1,2$, then writing
\[\ell_1+\ell_2=d_1\nu+\ell,\qquad\nu\in\{0,1\},\quad\ell\in\{0,1,\ldots,d_1-1\},\]
we obtain
\[u_1+u_2=d_1(\tau_1+\tau_2+\nu d_2)+d_2\ell\in \mathbb{E}.\]
Hence $\mathbb{E}$ is closed under addition and taking negatives.

Let $E_+=\mathbb{E} \cap \NN$. Since $d_1 \in \mathbb{E}$, the well-ordering principle implies that it has a smallest element; denote it by $d$. Thus there exist $\tau_0\in\ZZ$ and $\ell_0\in\{0,1,\ldots,d_1-1\}$ such that
\[d=d_1\tau_0+d_2\ell_0.\]
We claim that $d$ divides both $d_1$ and $d_2$. By the division algorithm,
\[d_1=q_1d+r_1,\qquad0\le r_1<d.\]
Using the expression for $d$ we obtain
\[r_1=d_1-q_1(d_1\tau_0+d_2\ell_0)=d_1(1-q_1\tau_0)+d_2(-q_1\ell_0).\]
Writing $-q_1\ell_0=xd_1+y$ with $x\in\ZZ$ and $y\in\{0,1,\ldots,d_1-1\}$ gives
\[r_1=d_1(1-q_1\tau_0+d_2x)+d_2y\in \mathbb{E}.\]
If $r_1>0$, then $r_1\in E_+$ and $r_1<d$, contradicting the minimality of $d$. Hence $r_1=0$ and therefore $d\mid d_1$.

A similar argument applied to
\[d_2=q_2d+r_2,\qquad0\le r_2<d,\]
shows that $d\mid d_2$. Thus $d$ is a common divisor of $d_1$ and $d_2$, and since $\gcd(d_1,d_2)=1$, we conclude that $d=1$. Hence $1\in \mathbb{E}$.

Since $\mathbb{E}$ contains $1$, is closed under addition, and contains the negatives of its elements, it follows that $\mathbb{E}=\ZZ$.

To prove uniqueness, suppose
\[n=d_1\tau_1+d_2\ell_1=d_1\tau_2+d_2\ell_2,\]
with $\ell_1,\ell_2\in\{0,1,\ldots,d_1-1\}$. Subtracting the two expressions gives
\[d_1(\tau_1-\tau_2)=d_2(\ell_2-\ell_1).\]
Since $\gcd(d_1,d_2)=1$, it follows that $d_1\mid(\ell_2-\ell_1)$. But $|\ell_2-\ell_1|<d_1$, hence $\ell_1=\ell_2$, and consequently $\tau_1=\tau_2$. Thus the representation is unique.
\end{proof}

\begin{remark}
In the particular case $d_2=1$, Lemma \ref{Euclidgen} reduces to the usual Euclidean division. Hence every integer $x\in\ZZ$ can be written uniquely in the form
\[x=N\tau+k,\qquad\tau\in\ZZ,\quad k\in\{0,\ldots,N-1\}.\]
Applying Lemma \ref{Euclidgen} again with $d_1=m$ and $d_2=N$, we obtain that for each $n\ge0$ there exist unique integers
\[k(n)\in\{0,\ldots,N-1\},\quad\ell(n)\in\{0,\ldots,m-1\},\quad\tau(n)\in\ZZ,\]
such that
\[n=m\bigl(N\tau(n)+k(n)\bigr)+N\ell(n).\]
\end{remark}

Since $\gcd(m,N)=1$, the multiplication by $m$ is invertible modulo $N$. Hence for each $n\ge0$, there exists a unique $k(n)\in\{0,\ldots,N-1\}$ such that
\[n\equiv mk(n)\pmod N,\]
which means that $n-mk(n)=Ns$ for a unique integer $s$. Writing $s=N\tau(n)+\ell(n)$ with $\tau(n)\in\ZZ$ and $\ell(n)\in\{0,\ldots,m-1\}$ gives the decomposition
\[n=m\bigl(N\tau(n)+k(n)\bigr)+N\ell(n),\]
which is unique.

\section{Examples}\label{sec:examples}

We take $a=1$ throughout this section. We shall use $x=z^N$ for the
variable of $p_n$ and $\rho=|z|$ for the distance to the origin.
For coprime lags, $x=(-1)^{m+1}\rho^N$ at a zero of a nontrivial $t_n$ off the origin. In the noncoprime case we use the reduced variable $z^M$.

\begin{figure}[H]
\centering
\begin{tikzpicture}[font=\footnotesize,>=Stealth]
\begin{scope}[shift={(0cm,0)},x=0.68cm,y=0.68cm]
 \draw[->,very thin,opacity=.52] (-3.33,0)--(3.33,0);
 \draw[->,very thin,opacity=.52] (0,-3.33)--(0,3.33);
 \node[above left,inner sep=2pt,yshift=3pt] at (3.33,0) {$\Re z$};
 \node[below left,inner sep=2pt] at (0,3.33) {$\Im z$};
 \draw[thin] (2,.065)--(2,-.065) node[below,font=\scriptsize] {$2$};
 \foreach \ang in {60,180,300}{
   \draw[thin,densely dashed,opacity=.65] (0,0)--(\ang:3.19);
   \foreach \r in {0.465732,2.147155}
     \draw[fill=white,line width=.55pt] (\ang:\r) circle[radius=1.19pt];
   \foreach \r in {0.308131,1.085962,2.988476}
     \fill (\ang:\r) ++(0,1.4pt)--++(1.4pt,-1.4pt)--++(-1.4pt,-1.4pt)--++(-1.4pt,1.4pt)--cycle;}
 \node at (0,-3.786) {$\circ\ t_{12}\qquad \blacklozenge\ t_{18}$};
\end{scope}

\begin{scope}[shift={(5.04cm,0)},x=0.67cm,y=0.67cm]
 \draw[->,very thin,opacity=.52] (-3.38,0)--(3.38,0);
 \draw[->,very thin,opacity=.52] (0,-3.38)--(0,3.38);
 \node[above left,inner sep=2pt,yshift=3pt] at (3.38,0) {$\Re z$};
 \node[below left,inner sep=2pt] at (0,3.38) {$\Im z$};
 \draw[thin] (-2,.065)--(-2,-.065) node[below,font=\scriptsize] {$-2$};
 \foreach \ang in {0,72,144,216,288}{
   \draw[thin,densely dashed,opacity=.65] (0,0)--(\ang:3.24);
   \foreach \r in {0.447085,2.236711}
     \draw[fill=white,line width=.55pt] (\ang:\r) circle[radius=1.19pt];
   \foreach \r in {0.293216,1.101624,3.095839}
     \fill (\ang:\r) ++(0,1.4pt)--++(1.4pt,-1.4pt)--++(-1.4pt,-1.4pt)--++(-1.4pt,1.4pt)--cycle;}
 \node at (0,-3.843) {$\circ\ t_{30}\qquad \blacklozenge\ t_{45}$};
\end{scope}
\begin{scope}[shift={(10.08cm,0)},x=1.08cm,y=1.08cm]
 \draw[->,very thin,opacity=.52] (-2.1,0)--(2.1,0);
 \draw[->,very thin,opacity=.52] (0,-2.1)--(0,2.1);
 \node[above left,inner sep=2pt,yshift=3pt] at (2.1,0) {$\Re z$};
 \node[below left,inner sep=2pt] at (0,2.1) {$\Im z$};
 \draw[thin] (-1,.065)--(-1,-.065) node[below,font=\scriptsize] {$-1$};
 \foreach \ang in {0,120,240}{
   \draw[thin,densely dashed,opacity=.65] (0,0)--(\ang:1.96);
   \foreach \r in {0.377988,1.000000,1.481552,1.785688}
     \draw[fill=white,line width=.55pt] (\ang:\r) circle[radius=1.19pt];}
 \node at (0,-2.387) {$\circ\ t_{24}$};
\end{scope}
\end{tikzpicture}
\caption{Zeros of $t_n$ for $a=1$. From left to right the lags
$(m,N)$ are $(2,3)$, $(3,5)$ and $(2,6)$. The last panel shows the
three arms of the reduced problem with lags $(1,3)$.}
\label{fig:stars}
\end{figure}
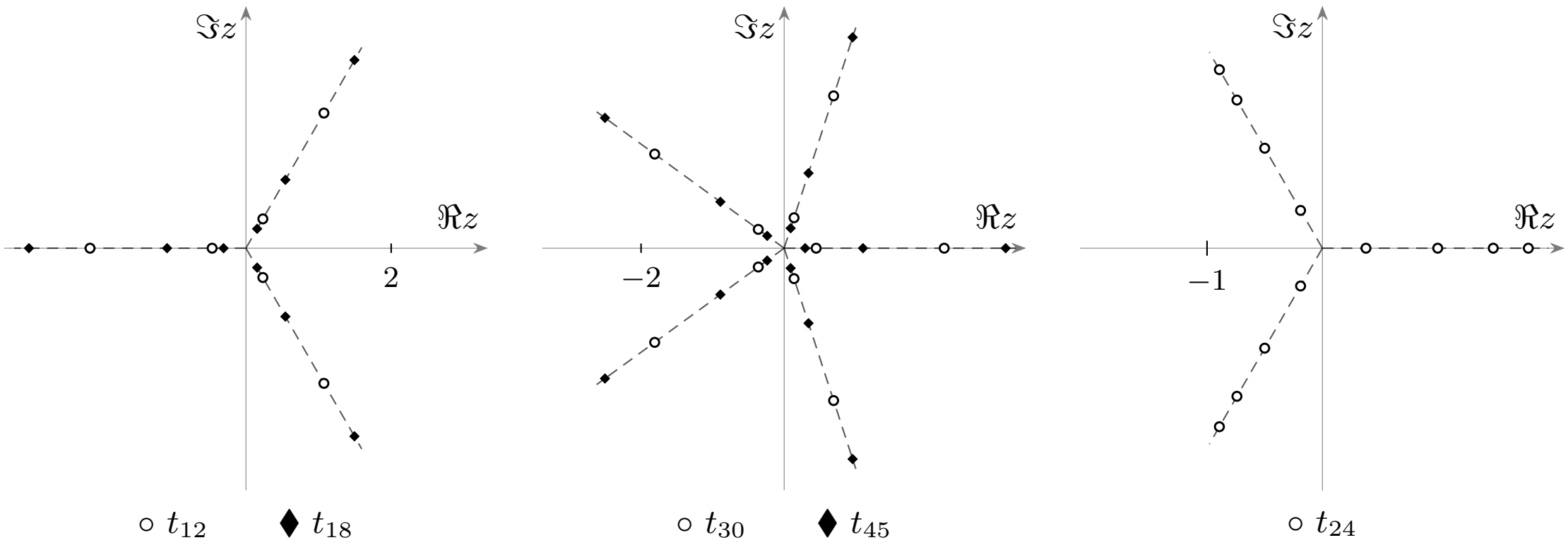

We next illustrate the distribution and interlacing properties of the zeros on starlike sets consisting of three and five arms. For $m=2$ and $N=3$, the recurrence relation \eqref{recurrencecomponent0} gives
\[
 t_6(z)=x+1,\qquad t_{12}(z)=x^2+10x+1,\qquad
 t_{18}(z)=x^3+28x^2+35x+1 .
\]
The three arms have arguments $\pi/3,\pi,5\pi/3$. For $m=3$, $N=5$,
we obtain instead
\[
 t_{30}(z)=x^2-56x+1,\qquad
 t_{45}(z)=x^3-286x^2+462x-1 .
\]
Here one arm coincides with the positive real axis. The first two panels
of Figure~\ref{fig:stars} illustrate Theorem~\ref{main}. In both cases
the difference of the indices is $mN$, so the polynomial of higher
index contributes the first and the last zero on each arm.

Let us now take $m=2$, $N=6$. All the odd terms vanish identically.
By the observation made in the Introduction and the recurrence relation \eqref{recurrencecomponent0}, $u_h=t_{2h}$ satisfies $u_h=zu_{h-1}-u_{h-3}$. Thus
$t_6(z)=z^3-1$ and $t_{12}(z)=z^6-4z^3+1$. The three arms are
rotated through $\pi/3$ with respect to the first example. In the last
panel we have plotted $t_{24}=u_{12}$. The polynomials $t_{24}$ and
$t_{36}=u_{18}$ have four and six zeros, respectively, on each arm,
so that their zeros cannot interlace.

\begin{figure}[H]
\centering
\begin{tikzpicture}[x=3.92cm,y=.58cm,font=\footnotesize,>=Stealth]
 \foreach \y/\idx in {2/6,1/12,0/18}{
  \node[anchor=east] at (-.04,\y) {$t_{\idx}$};
  \draw[thin,opacity=.55] (0,\y)--(3.12,\y);}
 \draw[thin,->] (0,-.8)--(3.22,-.8) node[right] {$\rho$};
 \foreach \x in {0,0.5,1,1.5,2,2.5,3}{
   \draw (\x,-.73)--(\x,-.87) node[below] {$\x$};}
 \foreach \x/\y in {1/2,0.465732/1,2.147155/1,0.308131/0,1.085962/0,2.988476/0}{
  \draw[densely dotted,opacity=.6] (\x,\y)--(\x,-.8);}
 \fill (1,2) circle[radius=2pt];
 \foreach \x in {0.465732,2.147155}
  \draw[fill=white,line width=.7pt] (\x,1) circle[radius=2.1pt];
 \foreach \x in {0.308131,1.085962,2.988476}
  \fill (\x,0) circle[radius=1.8pt];
\end{tikzpicture}
\caption{Radii on a fixed arm for $(m,N)=(2,3)$. Each pair of
consecutive rows interlaces. The first and third rows do not.}
\label{fig:radial}
\end{figure}
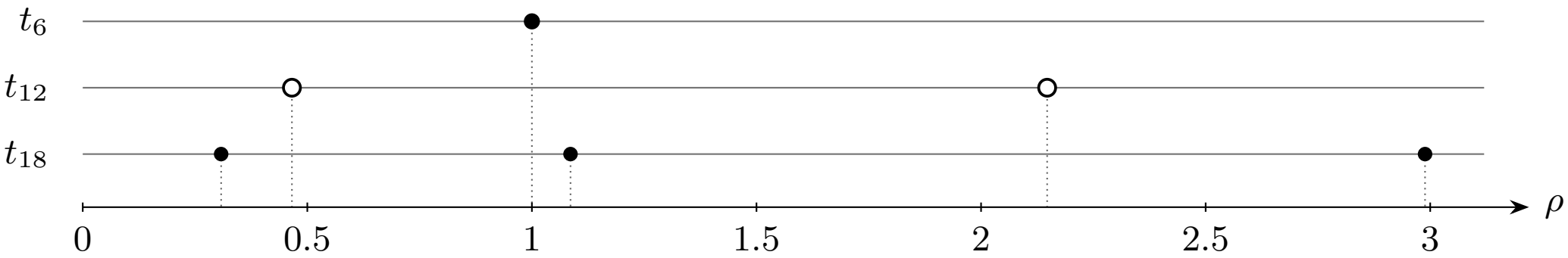

To illustrate the effect of different shifts on the zero distribution, we next compare the radial positions of the zeros along a single arm of the star. For $(m,N)=(2,3)$ the radius of the zero of $t_6$ on any arm is $1$.
The two radii of $t_{12}$ are $(5\mp2\sqrt{6})^{1/3}$. Successive rows in Figure~\ref{fig:radial} illustrate the shift $6$. In contrast, for $s=m+N=5$, $t_{13}(z)=-2z^2(3z^3+5)$ contributes only one radius, whereas $t_{18}$ contributes three.

\begin{figure}[H]
\centering
\begin{tikzpicture}[font=\footnotesize,>=Stealth]
\begin{scope}[shift={(0cm,0)},x=0.945cm,y=0.945cm]
 \draw[->,very thin,opacity=.52] (-3.54,0)--(3.54,0);
 \draw[->,very thin,opacity=.52] (0,-3.54)--(0,3.54);
 \node[above left,inner sep=2pt,yshift=3pt] at (3.54,0) {$\Re z$};
 \node[below left,inner sep=2pt] at (0,3.54) {$\Im z$};
 \foreach \x in {1,2,3}{
  \draw[thin] (\x,.044)--(\x,-.044);
  \draw[thin] (.044,\x)--(-.044,\x);}
 \foreach \x in {1,2,3} \node[below,font=\scriptsize] at (\x,-.04) {$\x$};
 \foreach \ang in {36,108,180,252,324}{
   \draw[thin,densely dashed,opacity=.65] (0,0)--(\ang:3.4);
   \foreach \r in {0.706707,1.366354,2.512195}
     \draw[fill=white,line width=.55pt] (\ang:\r) circle[radius=1.35pt];
   \foreach \r in {0.293415,0.867860,1.487567,2.639928}
     \fill (\ang:\r) ++(0,1.6pt)--++(1.6pt,-1.6pt)--++(-1.6pt,-1.6pt)--++(-1.6pt,1.6pt)--cycle;}
 \fill (0,0) circle[radius=1.75pt];
 \node at (0,-3.889) {$m=2,\quad \circ\ t_{36}\qquad \blacklozenge\ t_{40}$};
\end{scope}
\begin{scope}[shift={(7.74cm,0)},x=0.945cm,y=0.945cm]
 \draw[->,very thin,opacity=.52] (-3.54,0)--(3.54,0);
 \draw[->,very thin,opacity=.52] (0,-3.54)--(0,3.54);
 \node[above left,inner sep=2pt,yshift=3pt] at (3.54,0) {$\Re z$};
 \node[below left,inner sep=2pt] at (0,3.54) {$\Im z$};
 \foreach \x in {-3,-2,-1}{
  \draw[thin] (\x,.044)--(\x,-.044);
  \draw[thin] (.044,\x)--(-.044,\x);}
 \foreach \x in {-3,-2,-1} \node[below,font=\scriptsize] at (\x,-.04) {$\x$};
 \foreach \ang in {0,72,144,216,288}{
   \draw[thin,densely dashed,opacity=.65] (0,0)--(\ang:3.4);
   \foreach \r in {0.874235,2.774774}
     \draw[fill=white,line width=.55pt] (\ang:\r) circle[radius=1.35pt];
   \foreach \r in {0.293216,1.101624,3.095839}
     \fill (\ang:\r) ++(0,1.6pt)--++(1.6pt,-1.6pt)--++(-1.6pt,-1.6pt)--++(-1.6pt,1.6pt)--cycle;}
 \fill (0,0) circle[radius=1.75pt];
 \node at (0,-3.889) {$m=3,\quad \circ\ t_{39}\qquad \blacklozenge\ t_{45}$};
\end{scope}
\end{tikzpicture}
\caption{Zeros for $N=5$. The circles represent $t_{n-2m}$ and
the diamonds represent $t_n$. The filled point at the origin has
multiplicity three. On the left $x=-\rho^5$ and on the right $x=\rho^5$.}
\label{fig:june}
\end{figure}
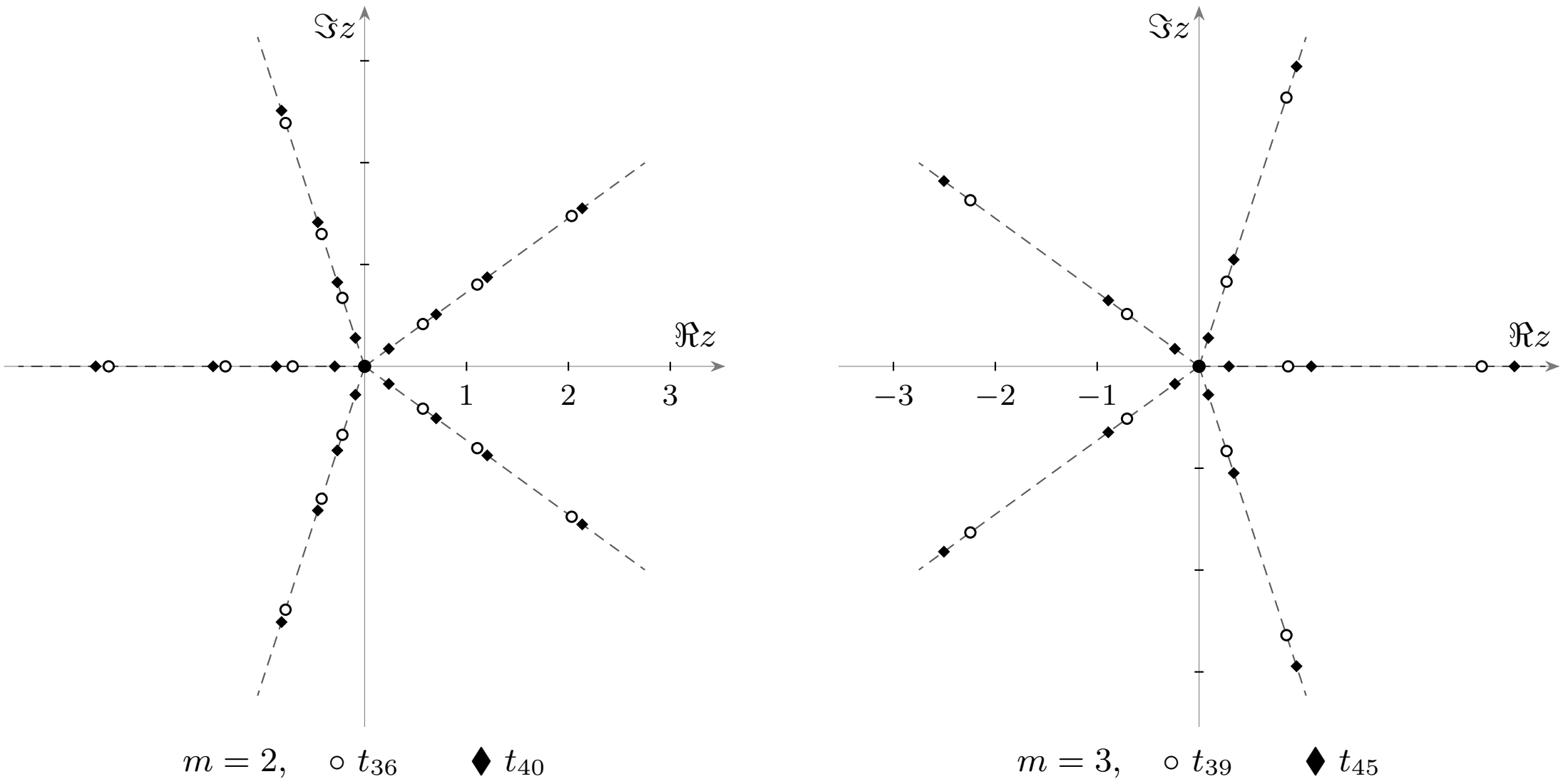

We next illustrate the interlacing properties of the zeros of $t_{n-2m}$ and $t_n$ for different values of $m$, keeping $N$ fixed. We return to the quotient of determinants considered in the proof of Theorem~\ref{main}. With $N=5$ we can compare the two choices $m=2$ and $m=3$ in the same scale. For $m=2$ we obtain
\[
 t_{36}(z)=z^3(x^3+105x^2+495x+84),\qquad
 t_{40}(z)=x^4+136x^3+1001x^2+462x+1 .
\]
For $m=3$ we take $t_{45}$ as above and $t_{39}(z)=z^3(x^2-165x+84)$. In both cases $k(n)=0$ and $k(n-2m)=3$. Hence $t_{n-2m}$ has a triple zero at the origin and $t_n$ has the smallest positive radius on every arm. Figure~\ref{fig:june} shows the rotation through $\pi/5$ when we pass from one family to the other. For comparison, keeping $m=3$ and taking $n=51$, we have $k(51)=2$. Now the three radii of $t_{45}$ alternate with the three radii of $t_{51}$, starting with a zero of $t_{45}$.

\section*{Acknowledgements}
EJH acknowledges Ministerio de Ciencia, Innovaci\'{o}n y Universidades--Agencia Estatal de Investigaci\'{o}n, research project PID2024-155133NB-I00, \textit{Ortogonalidad, Aproximaci\'{o}n e Integrabilidad: Aplicaciones en Procesos Estoc\'{a}sticos Cl\'{a}sicos y Cu\'{a}nticos}, for its support.

\end{document}